\documentclass[12pt,a4paper]{amsart}

\usepackage{pifont}
\usepackage{amsthm}
\usepackage[a4paper, margin=25mm]{geometry}
\usepackage{amsmath}
\usepackage{tcolorbox}
\usepackage{varwidth}
\usepackage[dvipsnames]{xcolor}
\usepackage{unicode-math}
\usepackage{fontspec}
\usepackage{polyglossia}
\usepackage{enumitem}
\usepackage{hyperref}
\usepackage{tikz}
\usepackage{booktabs}
\setdefaultlanguage{english}
\usepackage[autostyle]{csquotes}
\usepackage{amsthm}
\usepackage{float}
\usepackage{mathtools}
\usetikzlibrary{hobby}
\usetikzlibrary{patterns}
\usetikzlibrary{patterns.meta}
\usetikzlibrary{arrows.meta}
\usetikzlibrary{calc}

\definecolor{figbody}{HTML}{B09A80}
\definecolor{figA}{HTML}{C2492E}
\definecolor{figB}{HTML}{E9A616}
\newcommand{\figopacity}{0.35}
\colorlet{figbodytint}{figbody!35!white}
\tikzset{
    fig/.style        = {line join=round, font=\footnotesize},
    major grid/.style = {draw=black!42, line width=0.38pt},
    minor grid/.style = {draw=gray!23, line width=0.28pt},
    body/.style       = {fill=figbody, fill opacity=\figopacity},
    piece a/.style    = {fill=figA, fill opacity=\figopacity},
    piece b/.style    = {fill=figB, fill opacity=\figopacity},
    outline/.style    = {draw=black, line width=0.9pt},
    excluded/.style   = {outline, dash pattern=on 2.4pt off 1.8pt},
    thin line/.style  = {draw=black!70, line width=0.4pt},
    dilate/.style     = {fill=figbody, fill opacity=0.16},
    pt/.style         = {circle, draw=black, fill=black, line width=0.5pt, inner sep=0pt, minimum size=3pt},
    open pt/.style    = {pt, fill=white, line width=0.8pt, minimum size=4.2pt},
    lab/.style        = {inner sep=1.5pt, font=\footnotesize},
}
\newcommand{\avector}[3]{\path let \p1 = (#2,#3), \n1 = {atan2(\y1,\x1)} in node[pt, label={[lab]\n1:$a_{#1}$}] at (\p1) {};}
\pgfdeclarehorizontalshading{figfadeleft}{100bp}{color(0bp)=(white); color(25bp)=(white); color(42bp)=(figbodytint); color(100bp)=(figbodytint)}

\newcommand{\ZZ}{\mathbb{Z}}
\newcommand{\QQ}{\mathbb{Q}}
\newcommand{\RR}{\mathbb{R}}
\newcommand{\calP}{\mathcal{P}}
\newcommand{\calL}{\mathcal{L}}
\newcommand{\calR}{\mathcal{R}}
\newcommand{\calA}{\mathcal{A}}
\newcommand{\calB}{\mathcal{B}}
\newcommand{\calC}{\mathcal{C}}
\newcommand{\calU}{\mathcal{U}}
\newcommand{\calD}{\mathcal{D}}
\newcommand{\calQ}{\mathcal{Q}}

\newcommand{\conv}[1]{\operatorname{conv}\left(#1\right)}
\newcommand{\denom}[1]{\operatorname{denom}\big(#1\big) }
\newcommand{\ehr}[2]{\operatorname{ehr}_{#1} \left(#2\right) }

\theoremstyle{plain}
\newtheorem{theorem}{Theorem}[section]
\newtheorem{lemma}[theorem]{Lemma}

\newtheorem{corollary}[theorem]{Corollary}
\newtheorem{remark}[theorem]{Remark}
\theoremstyle{definition}
\newtheorem{definition}[theorem]{Definition}

\begin{document}

\title[Unbounded number of boundary points in pseudo-integral polygons]{Unbounded number of boundary points in pseudo-integral polygons}
\author[Aleksandr Lis]{Aleksandr Lis}
\address{Faculty of Computer Science, HSE University, Pokrovsky Boulevard 11, Moscow, 109028 Russia}
\email{aolis@edu.hse.ru}
\thispagestyle{empty}

\begin{abstract}
    A rational polygon is called \emph{pseudo-integral} if its Ehrhart quasi-polynomial is a polynomial. 
    We prove that for all integers $i \ge 2$ and $b \ge 1$ there exists a pseudo-integral polygon with exactly $i$ interior and $b$ boundary lattice points, which was previously known only for $b \le 5i + 4$.
    In contrast, we show that $b \le 11$ whenever $i = 1$. 
\end{abstract}

\maketitle

\section{Introduction}

For a polygon $\calP \subset \RR^2$, always assumed to be two-dimensional, we write $i(\calP)$ and $b(\calP)$ for the numbers of lattice points in the interior and on the boundary of $\calP$, respectively.
The question \enquote{which pairs $(i(\calP), b(\calP))$ may occur?} has a long history and depends on the type of polygon.

The first results naturally came from \textit{lattice} polygons, i.e., polygons which can be defined as the convex hull of finitely many points in $\ZZ^2$. 
One of the earliest results relating $i$ and $b$ is Pick's well-known formula.
\begin{theorem}[Pick, \cite{Pic99}]
    Any lattice polygon $\calP$ obeys $\operatorname{Area}(\calP)=i(\calP)+\frac{b(\calP)}{2}-1$.
\end{theorem}

However, it does not directly classify all attainable pairs $(i(\calP), b(\calP))$.
This was later done by Scott in the form of a neat theorem.

\begin{theorem}[Scott, \cite{Sco76}]
Let $\calP$ be a lattice polygon with $i(\calP)\ge1$. Then either $b(\calP) \le 2i(\calP) + 6$ or $(i(\calP), b(\calP)) = (1, 9)$ and $\calP$ is affine unimodular equivalent to the triangle $\conv{(0, 0), (3, 0), (0, 3)}$. Conversely, every pair $(i, b)$ with $i \ge 1$ and ${3 \le b ≤ 2i + 6}$ occurs.
\end{theorem}

By \textit{affine unimodular equivalence} we mean equivalence up to an \textit{affine unimodular transformation}, i.e., a map $\varphi: \RR^2 \to \RR^2$ of the form $v \mapsto Av+b$, $A \in \mathrm{GL}_2(\ZZ)$, $b \in \ZZ^2$.
The numbers $i(\calP)$ and $b(\calP)$ are invariant under such transformations. 

Continuing with families of polygons, the natural next step is to consider \textit{rational} polygons, whose vertices may be arbitrary points in $\QQ^2$. 
Without any restrictions, it is a straightforward exercise to construct such $\calP$ with $(i(\calP), b(\calP)) = (i, b)$ for any pair of non-negative integers $(i, b)$. 
However, once we fix the \textit{denominator} $\denom{\calP}$ of $\calP$, that is, the smallest positive integer $d$ such that $d\cdot\calP$ is a lattice polygon, the problem becomes nontrivial again, and $b$ can no longer be arbitrary.

\begin{theorem}[Bohnert--Springer, \cite{BS24}]\label{t13}
Let $\calP$ be a rational polygon of denominator $d \ge 2$ with $i \ge 1$ interior and $b$ boundary lattice points. Then ${b \le (d + 1)(i + 1) + 3}$ and equality holds if and only if $\calP$ is affine unimodular equivalent to the triangle \phantom{ } $\conv{(0,\frac{1}{d}), (0,-1), ((d + 1)(i + 1),-1)}$. Conversely, for every $d \ge 2$, every pair $(i, b)$ with $i \ge 1$ and ${0 \le b \le (d + 1)(i + 1) + 3}$ occurs.
\end{theorem}

The converse is not stated explicitly in \cite{BS24} for general $d$, but it follows from the equality cases of \cite[Theorem~1.2]{BS24}. For example, one can take
\[
\begin{aligned}
&\conv{(0, \tfrac{1}{d}), (0, -1), (b - 3, -1), (i + 1, 0)} && \text{for } b \ge 3,\\
&\conv{(0, \tfrac{1}{d}), (0, -\tfrac{1}{d}), (i + 1, 0)} && \text{for } b = 2,\\
&\conv{(0, \tfrac{1}{d}), (0, -\tfrac{1}{d}), (i + \tfrac{1}{d}, 0)} && \text{for } b = 1,\\
&\conv{(\tfrac{1}{d}, \tfrac{1}{d}), (\tfrac{1}{d}, -\tfrac{1}{d}), (i + \tfrac{1}{d}, 0)} && \text{for } b = 0.
\end{aligned}
\]

Alternatively, one can restrict attention to a class of polygons lying between lattice and rational polygons, which is defined in terms of \textit{Ehrhart theory}.
Recall that the \textit{Ehrhart function} of a bounded set $X \subset \RR^2$ is $\ehr{X}{t} = \left|tX \cap \ZZ^2\right|$, defined for $t \in \ZZ_{\ge 1}$.
As was shown by Ehrhart \cite{Ehr62}, for a rational polygon $\calP$ the function $\ehr{\calP}{t}$ is of the form $\operatorname{Area}(\calP)t^2 + a_1(t)t + a_0(t)$, where the coefficients $a_0, a_1 \colon \ZZ_{\ge 1} \to \QQ$ are periodic functions with integral periods.
Functions of this type are called \textit{quasi-polynomials}.
The least common multiple of the minimal periods of $a_0$ and $a_1$ is called the \textit{quasi-period} of~$\calP$.
Ehrhart also showed that the quasi-period always divides $\denom{\calP}$.
In some cases, however, it is strictly smaller than $\denom{\calP}$. This phenomenon is known as \textit{period collapse}.
We are specifically interested in the case where the quasi-period equals $1$, that is, where $\ehr{\calP}{t}$ is simply a polynomial in $t$.
Polygons with this property are called \textit{pseudo-integral} (\textit{PIPs} for short).
Every lattice polygon is a PIP: by Pick's formula, its Ehrhart function is ${\ehr{\calP}{t} = \operatorname{Area}(\calP)t^2 + \frac{b(\calP)}{2}t + 1}$.
The following characterization of pseudo-integral polygons is given in~\cite{MW05}.

\begin{theorem}[McAllister--Woods, \cite{MW05}]\label{t15}
A rational polygon $\calP$ is pseudo-integral if and only if for every $k = 1, \ldots, \denom{\calP}$ (equivalently, for every positive integer $k$) the following two conditions hold:
\begin{itemize}[label=\scriptsize\textbullet]
    \item $k\calP$ satisfies Pick's formula, that is, $\operatorname{Area}(k\calP) = i(k\calP) + \frac{b(k\calP)}{2} - 1$;
    \vspace*{3pt}
    \item $b(k\calP) = k \cdot b(\calP)$.
\end{itemize}
\end{theorem}

It is known from \cite{Boh24} that for pseudo-integral polygons of denominator $2$ with $i \ge 1$ the number $b$ attains every value in the range $2 \le b \le 2i+7$ and never exceeds $2i+7$.
More generally, Theorem~\ref{t13} bounds $b$ by a linear function of $i$ for rational polygons of any fixed denominator $d$, and hence for PIPs in particular.
However, no upper bound on $b$ in terms of $i$ alone has been known for PIPs.
In \cite{MW25}, PIPs realizing every pair $(i, b)$ of positive integers with $b \le 5i + 4$ were constructed by means of the \enquote{cutting and rearranging} technique of \cite{MW05, HM08}.

In this paper we show that no such bound exists as soon as $i \ge 2$.
Our first result, Theorem~\ref{t21}, gives an explicit family of polygons $\calP_{i,r}$, defined for all integers $i \ge 2$ and $r \ge 3$, each of which is pseudo-integral and has exactly $i$ interior and $r(i-1)+8$ boundary lattice points.
Pseudo-integrality of $\calP_{i,r}$ is established by the same technique: we cut the polygon into finitely many pieces and move them by affine unimodular transformations so that they assemble into lattice polygons, possibly with a part of the boundary removed.
Thus, for a fixed $i \ge 2$, the number of boundary lattice points of a PIP can be arbitrarily large.
However, the construction alone misses most values of $b$.
To recover the missing values, we prove Lemma~\ref{l33}, which allows us to decrease $b$ by exactly one while keeping the polygon pseudo-integral and leaving $i$ unchanged.
The lemma needs only mild assumptions on the polygon that hold for every $\calP_{i,r}$ and are preserved by the lemma.
Taken together, these results imply that pseudo-integral polygons have no \enquote{Scott-like} inequality in the case $i \ge 2$, and $b$ may indeed be arbitrary.

Finally, we show that the case $i = 1$ is different: the number of boundary lattice points is bounded.
In Theorem~\ref{t410} we prove that a pseudo-integral polygon with exactly one interior lattice point has at most $11$ boundary lattice points.
The proof exploits a property specific to this case: if the interior lattice point is the origin, then every non-zero lattice point of the plane lies on the boundary of an integral dilate of the polygon.
Geometrically, this reflects the fact that every edge of such a polygon is at lattice distance exactly $1$ from the origin. 
To use this property, we consider the gauge function $\gamma \colon \RR^2 \setminus \{0\} \to \RR_{>0}$ of~$\calP$, which assigns to a point~$u$ the unique $\lambda > 0$ such that $u$ lies on the boundary of~$\lambda\calP$.
It is convex, linear on the cone over each edge of $\calP$, and takes positive integer values at all non-zero lattice points.
We compute the generating function $\sum_{u \in \ZZ^2 \setminus \{0\}} z^{\gamma(u)}$ in two ways: by counting the lattice points on the boundary of each dilate $k\calP$, and by subdividing the plane into unimodular cones.
Comparing the two results, we express $b(\calP)$ through the values of $\gamma$ at the primitive lattice vectors that span these cones.
The bound then follows from the convexity of $\gamma$ and a classical identity for such collections of vectors.

\medskip
\noindent\textbf{Acknowledgements.}
The author thanks Ivan Arzhantsev for a careful reading of the paper and for valuable comments.

\medskip
\noindent\textbf{Declaration of generative AI use.}
During the preparation of this paper the author used Anthropic's Claude to polish the text and to assist with the proofs in the last section.
All output of the tool was reviewed and edited by the author, who takes full responsibility for the content of the paper.

\section{Construction of PIPs with a large number of boundary points}

In this section we show that a pseudo-integral polygon with a fixed number $i \ge 2$ of interior lattice points can have arbitrarily many boundary lattice points.
This is achieved by the following explicit family of polygons.

\begin{theorem}\label{t21}
    Let $i \ge 2$ and $r \ge 3$ be integers and set $m = r(i−1)$. Then the following polygon $\calP_{i, r}$ is pseudo-integral with $i(\calP_{i,r})=i$ and $b(\calP_{i,r})=m+8$:
    \[
    \conv{(-5, -1), (m+1, -1), \left(m+1, -\frac{r-1}{r}\right), \left(1, \frac{1}{r}\right), \left(-\frac{r+2}{r-2}, -\frac{1}{r-2}\right)}.
    \]
\end{theorem}
\begin{proof}
    First, we prove it is pseudo-integral by proving pseudo-integrality of its disjoint parts. We split it by $x=1$ into two pieces $\calL$ and $\calR$, assigning the boundary segment to the left piece $\calL$. 
    
    Note that $\calR$ equals $\conv{\left(1, \frac{1}{r}\right), \left(m+1, -\frac{r-1}{r}\right), (m+1, -1), (1, -1)}$, excluding its $[(1, -1), \left(1, \frac{1}{r}\right)]$ side. We cut it along $x=i$, assign the boundary segment $[(i, -1), (i, 0)]$ to the right half and then translate it by the lattice vector $(-m, 1)$.

    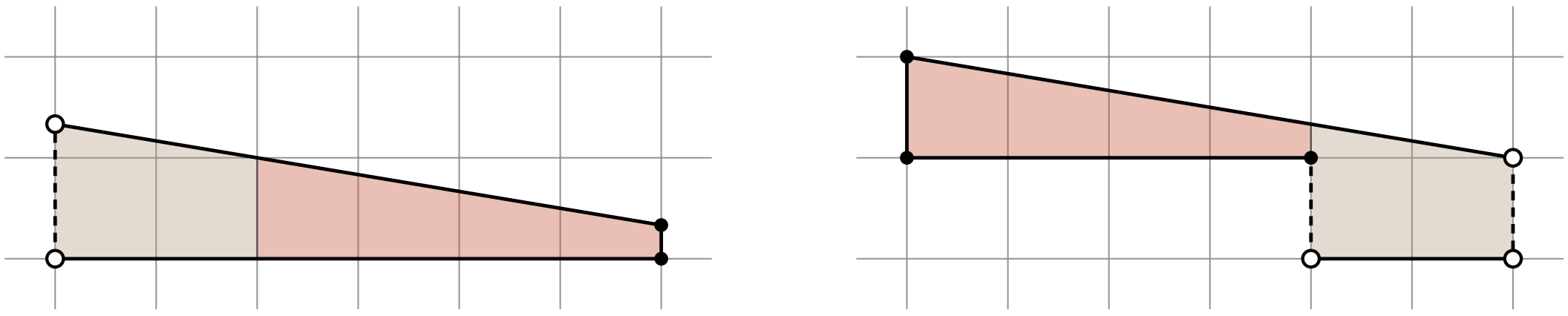
\begin{figure}[H]
    \centering
    \begin{tikzpicture}[fig, x=0.45cm, y=0.45cm]
        \draw[major grid, step=2] (-1,-3) grid (13,3);

        \fill[body]    (0,2/3) -- (4,0) -- (4,-2) -- (0,-2) -- cycle;
        \fill[piece a] (4,0) -- (12,-4/3) -- (12,-2) -- (4,-2) -- cycle;

        \draw[thin line] (4,0) -- (4,-2);
        \draw[outline]   (0,2/3) -- (12,-4/3) -- (12,-2) -- (0,-2);
        \draw[excluded]  (0,-2) -- (0,2/3);

        \node[open pt] at (0,-2) {};
        \node[open pt] at (0,2/3) {};
        \node[pt] at (12,-4/3) {};
        \node[pt] at (12,-2) {};
    \end{tikzpicture}
    \hspace{1cm}
    \begin{tikzpicture}[fig, x=0.45cm, y=0.45cm]
        \draw[major grid, step=2] (-9,-3) grid (5,3);

        \fill[body]    (0,2/3) -- (4,0) -- (4,-2) -- (0,-2) -- cycle;
        \fill[piece a] (-8,2) -- (0,2/3) -- (0,0) -- (-8,0) -- cycle;

        \draw[thin line] (0,0) -- (0,2/3);
        \draw[outline]   (0,0) -- (-8,0) -- (-8,2) -- (4,0);
        \draw[outline]   (4,-2) -- (0,-2);
        \draw[excluded]  (4,0) -- (4,-2);
        \draw[excluded]  (0,-2) -- (0,0);

        \node[pt] at (-8,2) {};
        \node[pt] at (-8,0) {};
        \node[pt] at (0,0) {};
        \node[open pt] at (4,0) {};
        \node[open pt] at (4,-2) {};
        \node[open pt] at (0,-2) {};
    \end{tikzpicture}
	\caption{The piece $\calR$ before and after rearrangement for $(i, r) = (3, 3)$.}
\end{figure}

As we can see, after the relocation the figure takes the form of a non-convex polygon with vertices in $\ZZ^2$ from which two lattice polygonal paths, $[(1,-1), (1, 0))$ and $[(i,-1), (i, 0)]$, are excluded.
Strictly speaking, it is not a lattice polygon, and not even a polygon: it is not convex, and a part of its boundary is missing.
Nevertheless, its Ehrhart function is a polynomial, because Pick's formula holds for non-convex polygons with vertices in $\ZZ^2$ as well, and the Ehrhart function of a lattice polygonal path is a polynomial too.
Slightly abusing the terminology, we will call such sets pseudo-integral too.
 
Now we turn our attention to the left-hand part $\calL$, which can be expressed as a quadrilateral $\conv{(-5, -1), (1, -1), \left(1, \frac{1}{r}\right), \left(-\frac{r+2}{r-2}, -\frac{1}{r-2}\right)}$. 
For convenience we can define $\left(-\frac{k+2}{k-2}, -\frac{1}{k-2}\right)$ as $v_k$, $k \ge 3$, and the origin $(0, 0)$ as just $0$. 
Then we make an observation: $v_3=(-5, -1)$, all $v_r$ belong to the line $4y=x+1$ and as $r$ increases $v_r$ approaches $(-1, 0)$ monotonically. 
With this in mind, we start constructing $\calL$ from the lattice trapezoid $\conv{(-5, -1), (1, -1), (1, 0), (-1, 0)}$ with $[(-1, 0), 0)$ excluded, which is again pseudo-integral.
We mark two points $v_r$ and $v_{r+2} = \left(-\frac{r+4}{r}, -\frac{1}{r}\right)$ on its side $[(-5, -1), (-1, 0)]$, connect them with the origin and get three disjoint pieces:
\[
\begin{aligned}
    \calA &= \conv{(-5, -1), (1, -1), (1, 0), 0, v_r}, \\
    \calB &= \conv{0, v_r, v_{r + 2}} \setminus \left([0, v_r] \cup [0, v_{r+2}]\right), \\
    \calC &= \conv{0, (-1, 0), v_{r+2}} \setminus [0, (-1, 0)].
\end{aligned}
\]

Now we start moving pieces $\calB$ and $\calC$ with affine unimodular transformations. We set two matrices $M_{\calB}$ and $M_{\calC}$ from $\mathrm{SL}_2(\ZZ)$ which will define linear maps:
\[
M_{\calB} = \begin{bmatrix}
    -(r+1) & (r+2)^2 \\
    -1 & r+3
\end{bmatrix},
\qquad
M_{\calC} = \begin{bmatrix}
    -1 & 4 \\
    0 & -1
\end{bmatrix}.
\]
Pentagon $\calA$ stays intact, but triangles $\calB$ and $\calC$ are transformed by $M_{\calB}$ and $M_{\calC}$ respectively:
\begin{itemize}[label=\scriptsize\textbullet, leftmargin=2em]
    \item By applying $M_{\calB}$ to $\calB$ we get $\calB'=\conv{0, v_{r}, \left(1, \frac{1}{r}\right)} \setminus \left([0, v_r] \cup \left[0, \left(1, \frac{1}{r}\right)\right]\right)$ since $M_{\calB} v_r = v_r$ and $M_{\calB} v_{r+2} = \left(1, \frac{1}{r}\right)$.
    \item By applying $M_{\calC}$ to $\calC$ we get $\calC' = \conv{0, (1, 0), \left(1, \frac{1}{r}\right)} \setminus [0, (1, 0)]$ since $M_{\calC} v_{r+2} = \left(1, \frac{1}{r}\right)$ and $M_{\calC} \begin{bsmallmatrix} -1 \\ 0 \end{bsmallmatrix} = \left(1, 0\right)$.
\end{itemize}
We obtain a PIP $\calA \sqcup \calB' \sqcup \calC' = \calL$ as shown in the figure.

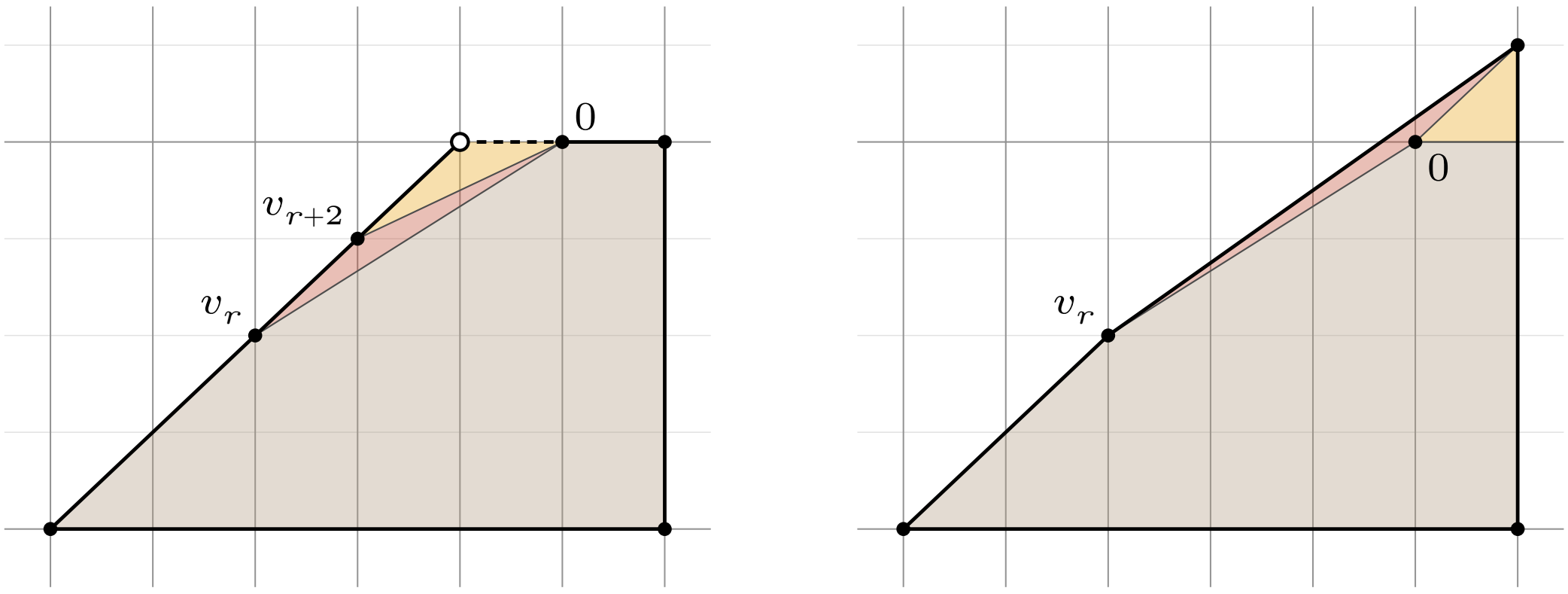
\begin{figure}[H]
    \centering
    \begin{tikzpicture}[fig, x=0.45cm, y=1.7cm]
        \foreach \y in {-2,-1.5,...,0.5} \draw[minor grid] (-10.9,\y) -- (2.9,\y);
        \draw[major grid, step=2] (-10.9,-2.3) grid (2.9,0.7);

        \fill[body]    (-10,-2) -- (2,-2) -- (2,0) -- (0,0) -- (-6,-1) -- cycle;
        \fill[piece a] (-6,-1) -- (0,0) -- (-4,-1/2) -- cycle;
        \fill[piece b] (-4,-1/2) -- (0,0) -- (-2,0) -- cycle;

        \draw[thin line] (-6,-1) -- (0,0);
        \draw[thin line] (-4,-1/2) -- (0,0);
        \draw[outline]   (0,0) -- (2,0) -- (2,-2) -- (-10,-2) -- (-2,0);
        \draw[excluded]  (-2,0) -- (0,0);

        \node[pt] at (-10,-2) {};
        \node[pt] at (2,-2) {};
        \node[pt] at (2,0) {};
        \node[open pt] at (-2,0) {};
        \node[pt, label={[lab]above left:$v_r$}] at (-6,-1) {};
        \node[pt, label={[lab]above left:$v_{r+2}$}] at (-4,-1/2) {};
        \node[pt, label={[lab]above right:$0$}] at (0,0) {};
    \end{tikzpicture}
    \hspace{1cm}
    \begin{tikzpicture}[fig, x=0.45cm, y=1.7cm]
        \foreach \y in {-2,-1.5,...,0.5} \draw[minor grid] (-10.9,\y) -- (2.9,\y);
        \draw[major grid, step=2] (-10.9,-2.3) grid (2.9,0.7);

        \fill[body]    (-10,-2) -- (2,-2) -- (2,0) -- (0,0) -- (-6,-1) -- cycle;
        \fill[piece a] (-6,-1) -- (0,0) -- (2,1/2) -- cycle;
        \fill[piece b] (2,1/2) -- (0,0) -- (2,0) -- cycle;

        \draw[thin line] (-6,-1) -- (0,0);
        \draw[thin line] (2,1/2) -- (0,0);
        \draw[thin line] (0,0) -- (2,0);
        \draw[outline]   (-10,-2) -- (2,-2) -- (2,1/2) -- (-6,-1) -- cycle;

        \node[pt] at (-10,-2) {};
        \node[pt] at (2,-2) {};
        \node[pt] at (2,1/2) {};
        \node[pt, label={[lab]above left:$v_r$}] at (-6,-1) {};
        \node[pt, label={[lab]below right:$0$}] at (0,0) {};
    \end{tikzpicture}
	\caption{The construction of the piece $\calL$ for $r=4$.}
\end{figure}

\begin{figure}[H]
    \centering
    \begin{tikzpicture}[fig, x=0.35cm, y=1.3cm]
        \foreach \k in {-8,...,3} \draw[minor grid] (-12.9,\k/3) -- (28.9,\k/3);
        \draw[major grid, step=2] (-12.9,-2.8) grid (28.9,1.2);

        \filldraw[body, outline] (-10,-2) -- (26,-2) -- (26,-5/3) -- (2,1/3) -- (-4,-1/2) -- cycle;

        \node[pt] at (-10,-2) {};
        \node[pt] at (-4,-1/2) {};
        \node[pt] at (2,1/3) {};
        \node[pt] at (26,-2) {};
        \node[pt] at (26,-5/3) {};
        \node[circle, draw=black, fill=black, line width=0.5pt, inner sep=0pt, minimum size=1.3pt, label={[lab]below right:$0$}] at (0,0) {};
    \end{tikzpicture}
	\caption{The polygon $\calP_{3, 6}$ with $(i, b) = (3, 20)$, beyond the range ${b \le 5i+4}$ of \cite{MW25}.}
    \label{fig:kek}
\end{figure}
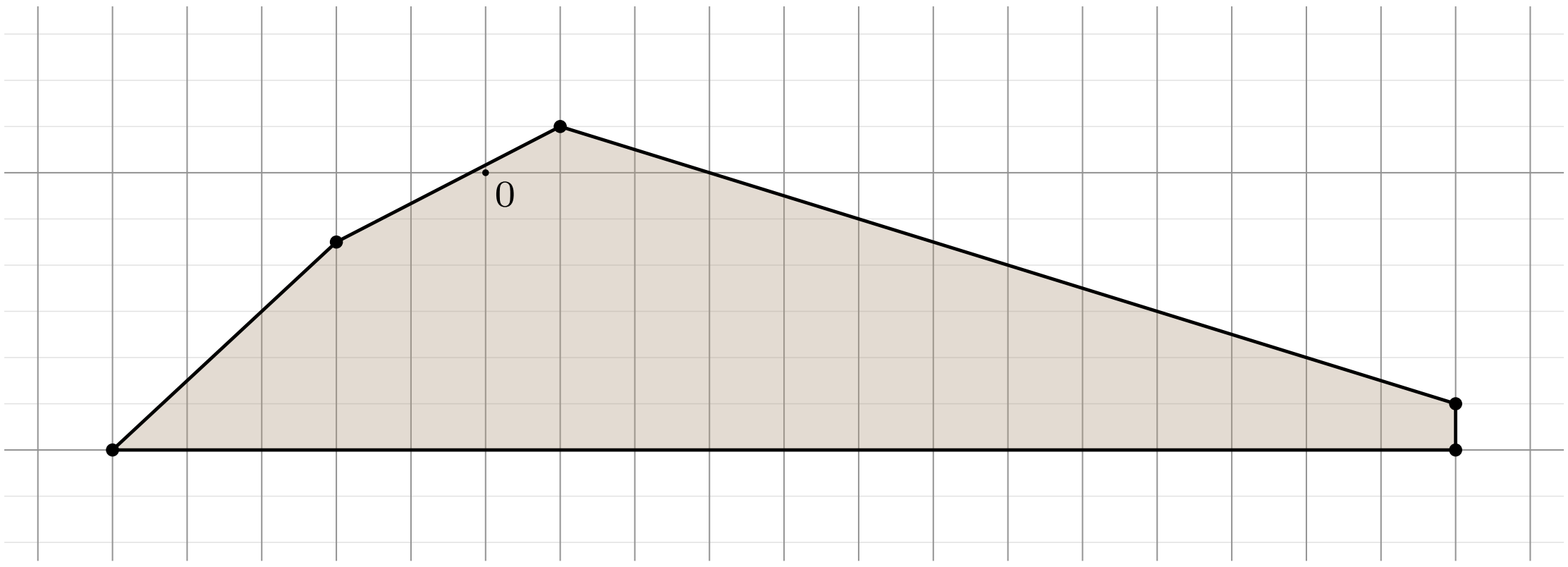

Now the only thing left is counting lattice points in $\calP_{i,r}$. There are exactly $i$ interior lattice points which all lie on $y=0$ and form a segment $\{0, 1, \ldots, i - 1\} \times \{0\}$. At the same time there are exactly $m+7$ boundary points $\{-5, -4, \ldots, m+1\} \times \{-1\}$ at $y=-1$ and one $(i, 0)$ at $y=0$, which sums up to $m+8$ in total. See the example of a full polygon in Figure~\ref{fig:kek}.

\end{proof}

\section{Reducing the number of boundary points}

In this section we show how to reduce the number of boundary lattice points of these polygons one at a time while keeping them pseudo-integral and preserving the number of interior lattice points.
This leads to the following result.

\begin{theorem}\label{t31}
    Let $i \ge 2$ and $b \ge 1$ be integers. Then there exists a PIP with $i$ interior and $b$ boundary lattice points.
\end{theorem}

To prove it, we first single out the class of polygons to which our reduction applies.
    \begin{definition}
        We call a polygon $\calP$ \emph{grounded} if it satisfies all these conditions:
    \begin{itemize}[label=\scriptsize\textbullet]
        \item The bottom left point of $\calP$ is a lattice point. 
        \item The bottom edge has length $b(\calP) - 2$.
        \item $i(\calP) > 0$.
    \end{itemize}
    \end{definition}
    The reduction itself is given by the following key lemma.
    \begin{lemma}\label{l33}
        Let $\calP$ be a \emph{grounded} PIP with $b(\calP) \ge 3$. Then there exists a \emph{grounded} PIP $\calP'$ with $i(\calP')=i(\calP)$ and $b(\calP') = b(\calP)-1$.
    \end{lemma}
    \begin{proof}
        We construct $\calP'$ from $\calP$ explicitly.
        For convenience translate $\calP$ so that its bottom left point is the origin.
        Split $\calP$ by $y=1$ and get two disjoint non-empty (since $i(\calP) > 0$) parts: upper $\calU$, including the cut itself, and lower $\calD$. 
        Now we define a unimodular transformation $\varphi$ which consists of a horizontal shearing along $y=0$ by $-1$, i.e., applying $\left[\begin{smallmatrix}
            1 & -1 \\ 0 & 1
        \end{smallmatrix}\right]$, and then translating by $(1, 0)$. Call $\calD'$ the image of $\calD$ under $\varphi$. 
        The shearing first moves all points with $y=1$ by vector $(-1, 0)$, so if we then translate them by $(1, 0)$, as we do in $\varphi$, we will \enquote{dock} $\calD'$ to $\calU$. So now we define $\calP'$ as $\calU \sqcup (\calD' \cap \calD)$, which is clearly convex, and it only remains to verify its properties.

        First we prove its pseudo-integrality. The left boundary $\ell$ of $\calD$ lies strictly to the left of that of $\calD'$, which we call $\ell'$, because $\varphi$ moves every point with $y < 1$ to the right. The same holds for the right boundaries. Denote the region between $\ell$ (inclusive) and $\ell'$ (exclusive) as $\calQ$. Thus $\calD \cap \calD'$ can be expressed as $\calD \setminus \calQ$ and $\calP'$ simply as $\calP \setminus \calQ$. Since $\calP$ is \textit{grounded} and $b(\calP) \ge 3$, $\calP$ has an edge on the line $y=0$ of length at least 1. This means that $(1, 0) \in \calP$ and therefore $\calQ \subset \calP$, so it is sufficient to prove pseudo-integrality of $\calQ$: $\ehr{\calP'}{t} = \ehr{\calP}{t} - \ehr{\calQ}{t}$.

        Pseudo-integrality of $\calQ$ is verified directly by counting lattice points in its dilates. Take any $t \in \ZZ_{\ge 1}$. Then $t\calQ \subset \RR \times [0, t]$ and for every integer $y_0$ in $[0, t]$ the cross-section of $t\calQ$ by the line $y=y_0$ is a half-open interval of length $t-y_0$, implied by the fact that $\varphi$ moves every point $(x, y) \in \ell$ to $(x + 1 - y, y)$, that is, by $1-y$ to the right. Since any half-open interval of integer length $k$ has exactly $k$ lattice points, $\ehr{\calQ}{t} = \frac{t(t+1)}{2}$ is a polynomial, which concludes the proof of pseudo-integrality.

        Lastly, since the leftmost lower point of $\calP'$ is $(1, 0)$, $\calP'$ has the same set of lattice points except for $(0, 0)$, which is a boundary point of $\calP$ and does not belong to $\calP'$. Therefore we conclude $i(\calP') = i(\calP)$, $b(\calP') = b(\calP) - 1$ and the length of the bottom edge decreased precisely by $1$, so $\calP'$ is \textit{grounded}.

    \end{proof}

    \begin{figure}[ht]
    \centering
    \begin{tikzpicture}[fig, x=3.5cm, y=3.5cm]
        \draw[major grid, step=1] (-0.25,-0.25) grid (1.25,1.25);

        \fill[piece a] (0,0) -- (0.08,0.45) -- (0.3,0.8) -- (0.62,1)
            -- (0.5,0.8) -- (0.63,0.45) -- (1,0) -- cycle;

        \draw[outline]  (1,0) -- (0,0) -- (0.08,0.45) -- (0.3,0.8) -- (0.62,1);
        \draw[excluded] (1,0) -- (0.63,0.45) -- (0.5,0.8) -- (0.62,1);

        \node[pt, label={[lab]below left:$0$}] at (0,0) {};
        \node[open pt] at (1,0) {};
        \node[open pt] at (0.62,1) {};

        \node[lab] at (0.05,0.62) {$\ell$};
        \node[lab] at (0.71,0.5) {$\ell'$};
        \node[lab] at (0.38,0.3) {$\calQ$};
    \end{tikzpicture}
	\caption{The region $\calQ$ between the boundaries $\ell$ and $\ell'$.}
    \end{figure}
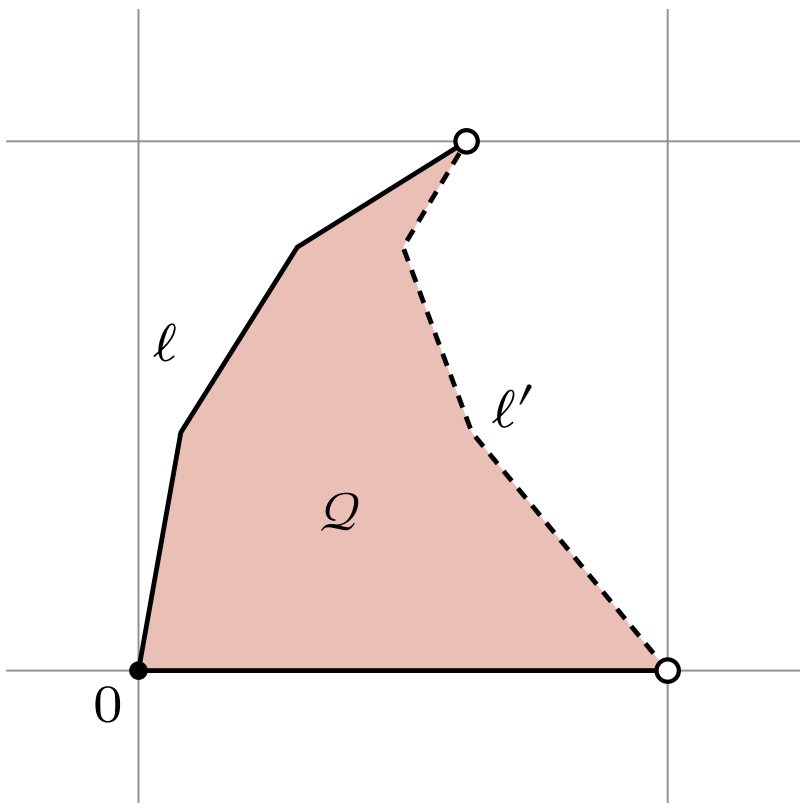

    \begin{proof}[Proof of Theorem~\ref{t31}]
    Using Theorem~\ref{t21}, we construct a PIP $\calP$ with $i(\calP) = i$ and $b(\calP) \ge b$. As a matter of fact, every $\calP_{i, r}$ is \textit{grounded} and so we can sequentially apply Lemma~\ref{l33} until we get a PIP with exactly $b$ boundary points, if $b \ge 2$. Finally, the case $b=1$ is covered by \cite{MM17}.

\end{proof}

As is known from \cite{MM17}, no pseudo-integral polygon has $b=0$ and therefore Theorem~\ref{t31} fully closes the question of attainable pairs $(i, b)$ for pseudo-integral polygons with $i \ge 2$, leaving open only PIPs with $i=1$, which we consider in the next section.
For the sake of completeness, recall that the Ehrhart polynomial $\ehr{\calP}{t}$ of a PIP $\calP$ equals $\left(i(\calP) + \frac{b(\calP)}{2} - 1\right)t^2 + \frac{b(\calP)}{2}t + 1$, which introduces infinitely many Ehrhart polynomials when substituting arbitrary $b(\calP)$ for a fixed $i(\calP)$.

\begin{corollary}
    Let $i \ne 1$ and $b$ be non-negative integers. A PIP with $i$ interior and $b$
    boundary lattice points exists if and only if either $i = 0$ and $b \ge 3$, or
    $i \ge 2$ and $b \ge 1$. 
\end{corollary}
\begin{proof}
    As was shown in \cite{MM17}, no PIP has $b = 0$ or $(i,b) \in \big\{(0,1),(0,2)\big\}$.
    The lattice triangle $\conv{(0,0),(b-2,0),(0,1)}$ realizes $(0,b)$ for $b \ge 3$,
    and the case $i \ge 2$ is covered by Theorem~\ref{t31}.
\end{proof}

\section{Pseudo-integral polygons with exactly one interior lattice point}

In this section we investigate PIPs with exactly one interior lattice point.
Let $\calP$ be such a polygon. Translating it by a lattice vector, we may assume that its interior lattice point is the origin. 
For every $u \in \RR^2 \setminus \{0\}$ we define $\gamma(u) = \min \{\lambda \in \RR_{>0} \mid u \in \lambda \calP\}$.
In other words, $\gamma(u)$ is the unique positive number such that $u$ lies on the boundary of $\gamma(u) \cdot \calP$.
We also set $\gamma(0) = 0$.
The function $\gamma$ is linear on every \textit{wedge} of $\calP$, that is, on the cone spanned by an edge of $\calP$, and convex on the whole plane $\RR^2$: its epigraph $\big\{(u, \lambda) \in \RR^2 \times \RR \mid \lambda \ge \gamma(u)\big\}$ is exactly the cone over $\calP$, i.e., the cone spanned by the vectors $(u, 1) \in \RR^3$ for all $u \in \calP$.
We begin with an auxiliary property of $\gamma$.
It can also be obtained from the fact that every edge of $\calP$ is at lattice distance exactly $1$ from the origin, see \cite[Proposition~3.3]{MW25} and \cite[Corollary~5.6]{Boh24}, but we give a direct proof for completeness and because of its simplicity.

\begin{lemma}\label{l41}
    For every $u \in \ZZ^2 \setminus \{0\}$ we have $\gamma(u) \in \ZZ_{\ge1}$.
\end{lemma}
\begin{proof}
    Since $\calP$ is pseudo-integral, it satisfies Pick's formula by Theorem~\ref{t15}, so $\operatorname{Area}(\calP) = i(\calP) + \frac{b(\calP)}{2} - 1 = \frac{b(\calP)}{2}$.
    Hence the Ehrhart polynomial of $\calP$ is $\ehr{\calP}{t} = \frac{b(\calP)}{2}t^2 + \frac{b(\calP)}{2}t + 1$.
    For $t \in \ZZ_{\ge1}$, the difference $\ehr{\calP}{t+1} - \ehr{\calP}{t}$ is the number of lattice points $u$ with $t < \gamma(u) \le t+1$, and
    \[
    \ehr{\calP}{t+1} - \ehr{\calP}{t} = \frac{b(\calP)}{2} (2t+1) + \frac{b(\calP)}{2} = b(\calP) \cdot (t+1) = b\big((t+1)\calP\big).
    \]
    Thus all lattice points $u$ with $t < \gamma(u) \le t+1$ lie on the boundary of $(t+1)\calP$, that is, satisfy $\gamma(u) = t+1$.
    In other words, no lattice point lies strictly between two neighbouring integral dilates of $\calP$.
    Finally, no lattice point $u \ne 0$ satisfies $\gamma(u) < 1$, since the origin is the only interior lattice point of $\calP$.
    This proves the lemma. 

\end{proof}

By the lemma above, $\gamma$ takes positive integer values at all non-zero lattice points, which allows us to work with formal power series.
Let $z$ be a formal variable, and let each lattice point $u \ne 0$ have \textit{penalty} $z^{\gamma(u)}$.
Our goal is to compute the sum $S = \sum\limits_{u \in \ZZ^2 \setminus \{0\}} z^{\gamma(u)}$ of the penalties of all non-zero lattice points in two ways and to derive a formula for $b(\calP)$ from it.
The first way is a straightforward calculation.

\begin{lemma}\label{l42}
    The sum $S$ equals $\displaystyle \frac{b(\calP)z}{(1-z)^2}$.
\end{lemma}
\begin{proof}
    By Lemma~\ref{l41}, for every non-zero lattice point $u$ the number $k = \gamma(u)$ is a positive integer, and $u$ lies on the boundary of the polygon $k\calP$.
    Hence for each integer $k > 0$ the number of lattice points $u$ with $\gamma(u) = k$ equals $b(k\calP)$, and $b(k\calP) = k\cdot b(\calP)$ since $\calP$ is pseudo-integral.
    Grouping the summands of $S$ according to the value of $\gamma$, we obtain
    \[
    S = \sum_{k=1}^\infty b(k\calP)z^k = b(\calP) \cdot \sum_{k=1}^\infty kz^k = \frac{b(\calP)z}{(1-z)^2}.
    \]
\end{proof}

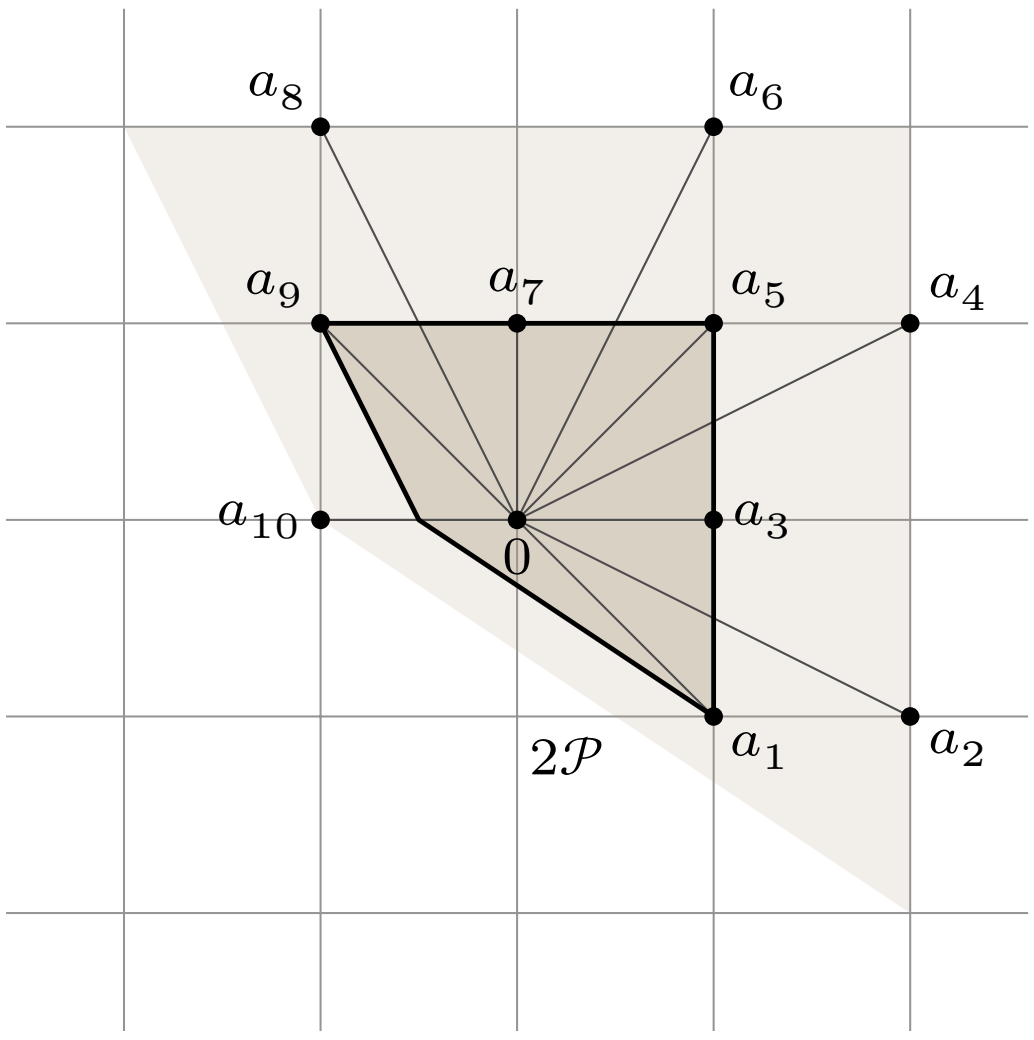
\begin{figure}[H]
    \centering
    \begin{tikzpicture}[fig, x=1.3cm, y=1.3cm]
        \draw[major grid, step=1] (-2.6,-2.6) grid (2.6,2.6);

        \fill[dilate] (-1,0) -- (2,-2) -- (2,2) -- (-2,2) -- cycle;
        \fill[body] (-0.5,0) -- (1,-1) -- (1,1) -- (-1,1) -- cycle;

        \foreach \x/\y in {1/-1, 2/-1, 1/0, 2/1, 1/1, 1/2, 0/1, -1/2, -1/1, -1/0}
            \draw[thin line] (0,0) -- (\x,\y);
        \draw[outline] (-0.5,0) -- (1,-1) -- (1,1) -- (-1,1) -- cycle;

        \avector{1}{1}{-1}
        \avector{2}{2}{-1}
        \avector{3}{1}{0}
        \avector{4}{2}{1}
        \avector{5}{1}{1}
        \avector{6}{1}{2}
        \avector{7}{0}{1}
        \avector{8}{-1}{2}
        \avector{9}{-1}{1}
        \avector{10}{-1}{0}
        \node[pt, label={[lab]below:$0$}] at (0,0) {};

        \node[lab] at (0.25,-1.2) {$2\calP$};
    \end{tikzpicture}
    \caption{The vectors $a_i$ for the polygon $\calP$ with vertices $(-\frac{1}{2}, 0)$, $(1, -1)$, $(1, 1)$, $(-1, 1)$.}
    \label{fig:vectors}
\end{figure}

For the second way, we consider all primitive lattice vectors that lie in the polygon $\denom{\calP} \cdot \calP$ and enumerate them in counterclockwise order as $a_1, \ldots, a_m$, see Figure~\ref{fig:vectors}.
The indices are taken modulo $m$, so that, for example, $a_0 = a_m$ and $a_{m+1} = a_1$.
Since $\denom{\calP} \cdot \calP$ is a lattice polygon containing the origin, the primitive vector in the direction of each of its vertices is one of the vectors $a_i$.
In particular, every vertex of $\calP$ lies on the ray spanned by some $a_i$.
\begin{remark}\label{r43}
    Any two consecutive vectors $a_i$ and $a_{i+1}$ satisfy $\det (a_i, a_{i+1}) = 1$.
\end{remark}
\begin{proof}
    It is sufficient to show that the triangle $T = \conv{0, a_i, a_{i+1}}$ contains no lattice points except for its vertices.
    The sign is positive because the vectors are numbered in counterclockwise order and the angle between consecutive vectors is less than $\pi$: otherwise the origin would not be an interior point of $\calP$.

    Suppose that $T$ contains a lattice point $w$ other than $0$, $a_i$ and $a_{i+1}$.
    Since $a_i$ and $a_{i+1}$ are primitive, $w$ does not lie on the sides $[0, a_i]$ and $[0, a_{i+1}]$, so the ray from the origin through $w$ passes strictly between the rays spanned by $a_i$ and $a_{i+1}$.
    Let $w'$ be the primitive lattice vector on this ray.
    All vertices of $T$ belong to the convex polygon $\denom{\calP} \cdot \calP$, hence $w' \in [0, w] \subset T \subset \denom{\calP} \cdot \calP$.
    Thus $w'$ is one of the vectors $a_1, \ldots, a_m$, and it lies strictly between $a_i$ and $a_{i+1}$, which is impossible because these two vectors are consecutive.
\end{proof}

For convenience, we denote $\gamma(a_i)$ by $c_i$ and $\det (a_{i-1}, a_{i+1})$ by $\lambda_i$.
Note that all $c_i$ are positive integers by Lemma~\ref{l41}, and all $\lambda_i$ are integers too.
\begin{remark}\label{r44}
    For every $i \in \{1, \ldots, m\}$ the equality $\lambda_i a_i = a_{i-1} + a_{i+1}$ holds. 
\end{remark}
\begin{proof}
    By Remark~\ref{r43}, the vectors $a_{i-1}$ and $a_i$ form a basis of $\ZZ^2$. Let $a_{i+1} = \mu a_{i-1} + \nu a_i$ for some $\mu, \nu \in \ZZ$.
    Then
    \[
    1 = \det(a_i, a_{i+1}) = -\mu
    \quad \text{and} \quad
    \lambda_i = \det(a_{i-1}, a_{i+1}) = \nu,
    \]
    that is, $a_{i+1} = \lambda_i a_i - a_{i-1}$.
    
\end{proof}

For each $i$, let $g_i$ be the sum of the penalties of all lattice points on the ray from the origin through $a_i$, the origin itself excluded.
Since $a_i$ is primitive, these points are $k a_i$ with $k \in \ZZ_{\ge 1}$, and $\gamma(k a_i) = c_i k$, so $g_i$ is a geometric series:
\[
g_i = \sum_{k=1}^\infty z^{c_i k} = \frac{z^{c_i}}{1 - z^{c_i}}.
\]
We now express $S$ in terms of the series $g_i$.

\begin{lemma}\label{l45}
    The sum $S$ can also be written as $\displaystyle \sum_{i=1}^m g_i + \sum_{i=1}^m g_i g_{i+1}$.
\end{lemma}
\begin{proof}
    The rays from the origin through $a_1, \ldots, a_m$ divide the plane into $m$ open sectors. Let $\sigma_i$ be the sector between the rays through $a_i$ and $a_{i+1}$.
    Every non-zero lattice point lies either on one of these rays or in one of these sectors.
    By the definition of $g_i$, the points on the rays contribute $\sum_{i=1}^m g_i$ to $S$.

    Consider now the sector $\sigma_i$.
    Since $\det (a_i, a_{i+1}) = 1$ by Remark~\ref{r43}, the vectors $a_i$ and $a_{i+1}$ form a basis of $\ZZ^2$, so the lattice points in $\sigma_i$ are exactly the points $\mu a_i + \nu a_{i+1}$ with $\mu, \nu \in \ZZ_{\ge 1}$, and this representation is unique.
    Recall that every vertex of $\calP$ lies on the ray through some $a_j$.
    Hence the closure of $\sigma_i$ is contained in a single wedge of $\calP$, on which $\gamma$ is linear, and therefore $\gamma(\mu a_i + \nu a_{i+1}) = c_i \mu + c_{i+1} \nu$.
    Thus the total penalty of the lattice points in $\sigma_i$ equals
    \[
    \sum_{\mu, \nu \ge 1} z^{c_i \mu + c_{i+1} \nu} = \sum_{\mu = 1}^\infty z^{c_i \mu} \cdot \sum_{\nu = 1}^\infty z^{c_{i+1} \nu} = g_i g_{i+1}.
    \]
    Summing over all sectors, we obtain the required equality.

\end{proof}

Combining Lemmas~\ref{l42} and~\ref{l45}, we obtain the following identity.

\begin{corollary}\label{c46}
    The series $g_1, \ldots, g_m$ satisfy the identity $\displaystyle \sum_{i=1}^m g_i + \sum_{i=1}^m g_i g_{i+1} = \frac{b(\calP)z}{(1-z)^2}$.
\end{corollary}

\noindent
We now use this identity to express $b(\calP)$ in terms of the numbers $c_1, \ldots, c_m$.
To this end, we set
\[
C = \sum_{i=1}^m \left(\frac{c_{i+1}}{c_i} + \frac{c_i}{c_{i+1}}\right).
\]

\begin{theorem}\label{t47}
    The number of boundary lattice points of $\calP$ is $b(\calP) = 3m - C$.
\end{theorem}
\begin{proof}
    We substitute $z = e^{-s}$ into the identity of Corollary~\ref{c46}, expand both sides as $s \to 0$ and compare the constant terms. After the substitution we have
    \[
    g_i = \frac{e^{-c_is}}{1-e^{-c_is}} = \frac{1}{e^{c_is} - 1}, \qquad
    \frac{z}{(1-z)^2} = \frac{e^{-s}}{(1-e^{-s})^2} = \frac{1}{e^s - 1} \cdot \left( \frac{1}{e^s - 1} + 1 \right).
    \]

    Next we use the expansion of the function $x \mapsto \frac{1}{e^x - 1}$ as $x \to 0$:
    \[
    \frac{1}{e^x - 1} = \frac{1}{x} - \frac{1}{2} + \frac{x}{12} + o(x).
    \]

    The constant terms of the summands, which we denote by the prefix $[s^0]$, are as follows:
    \[
    \begin{gathered}
        [s^0] g_i = -\frac{1}{2}, \qquad
        [s^0] g_i g_{i+1} = \frac{1}{4} + \frac{1}{12} \left( \frac{c_i}{c_{i+1}} + \frac{c_{i+1}}{c_i} \right), \\[10pt]
        [s^0] \frac{b(\calP)z}{(1-z)^2} = b(\calP) \cdot \left( -\frac{1}{4} + \frac{2}{12} \right) = -\frac{b(\calP)}{12}. \\[5pt]
    \end{gathered}
    \]

    Therefore, comparing the constant terms of the left- and right-hand sides of the identity in Corollary~\ref{c46}, we obtain
    \[
    -\frac{m}{2} + \frac{m}{4} + \frac{C}{12} = -\frac{b(\calP)}{12} \implies b(\calP) = 3m - C.
    \]
\end{proof}

Finally, we state one more fact.
It has a deeper algebraic meaning, can be derived from Noether's formula and appears in \cite{Ful93} and \cite{PRV00}, but we will use only its combinatorial interpretation.
\begin{theorem}[{\cite[Section~2.5]{Ful93}}, {\cite[Sections~8.1 and~9.1]{PRV00}}]\label{t48}
    Let $v_1, \ldots, v_{n}$ be lattice vectors listed in counterclockwise order around the origin, such that $\det (v_i, v_{i+1}) = 1$ for all $i$ (the indices are taken modulo $n$). Then
    \[
    \sum_{i=1}^{n} \det (v_{i-1}, v_{i+1}) = 3n - 12.
    \]
\end{theorem}

Applying Theorem~\ref{t48} to the vectors $a_1, \ldots, a_m$, we obtain ${\sum_{i=1}^m \lambda_i = 3m - 12}$. Moreover, each $\lambda_i$ can be bounded as follows.

\begin{remark}\label{r49}
    The inequality $\lambda_i c_i \le c_{i-1} + c_{i+1}$ holds for every $i \in \{1, \ldots, m\}$.
\end{remark}
\begin{proof}
    If $\lambda_i \le 0$, the inequality is obvious, since its right-hand side is positive.
    Otherwise, we use the equality $\lambda_i a_i = a_{i-1} + a_{i+1}$ of Remark~\ref{r44} and the fact that $\gamma$ is convex and linear on every ray from the origin:
    \[
    \lambda_i c_i = \gamma(\lambda_i a_i) = \gamma(a_{i-1} + a_{i+1}) \le \gamma(a_{i-1}) + \gamma(a_{i+1}) = c_{i-1} + c_{i+1}.
    \]
\end{proof}

Now we can formulate the main theorem of this section.
\begin{theorem}\label{t410}
    Every pseudo-integral polygon with exactly one interior lattice point has at most 11 boundary lattice points.
\end{theorem}
\begin{proof}
    First we prove the weaker bound $b(\calP) \le 12$.
    Applying Theorem~\ref{t48} to the vectors $a_1, \ldots, a_m$, then Remark~\ref{r49} and finally Theorem~\ref{t47}, we get
    \[
    3m-12 = \sum_{i=1}^m \lambda_i \le \sum_{i=1}^m \frac{c_{i-1} + c_{i+1}}{c_i} = C = 3m - b(\calP),
    \]
    that is, $b(\calP) \le 12$.

    To show that this inequality is strict, it is sufficient to prove that at least one of the inequalities in Remark~\ref{r49} is strict.
    Choose an index $j$ such that the ray from the origin through $a_j$ passes through a vertex of $\calP$. We claim that $\lambda_j c_j < c_{j-1} + c_{j+1}$.
    If $\lambda_j \le 0$, this is clear, so assume that $\lambda_j > 0$.
    For every $i$ the point $a_i/c_i$ belongs to the boundary of $\calP$ by the definition of $c_i$. In particular, $a_j/c_j$ is a vertex of $\calP$.
    Consider the convex combination of the points $a_{j-1}/c_{j-1}$ and $a_{j+1}/c_{j+1}$ with the positive coefficients $\frac{c_{j-1}}{c_{j-1}+c_{j+1}}$ and $\frac{c_{j+1}}{c_{j-1}+c_{j+1}}$ respectively, that is, the point
    \[
    w = \frac{a_{j-1} + a_{j+1}}{c_{j-1}+c_{j+1}} = \frac{\lambda_j}{c_{j-1} + c_{j+1}} a_j.
    \]
    The point $w$ belongs to $\calP$ and lies on the ray through $a_j$, but it does not coincide with $a_j/c_j$, because a vertex of a convex polygon is not an interior point of a segment joining two points of this polygon.
    Hence $w$ lies strictly between the origin and the boundary point $a_j/c_j$, which means that $\frac{\lambda_j}{c_{j-1}+c_{j+1}} < \frac{1}{c_j}$, or, equivalently, $\lambda_j c_j < c_{j-1} + c_{j+1}$.
    Therefore $b(\calP) < 12$, which completes the proof.

\end{proof}

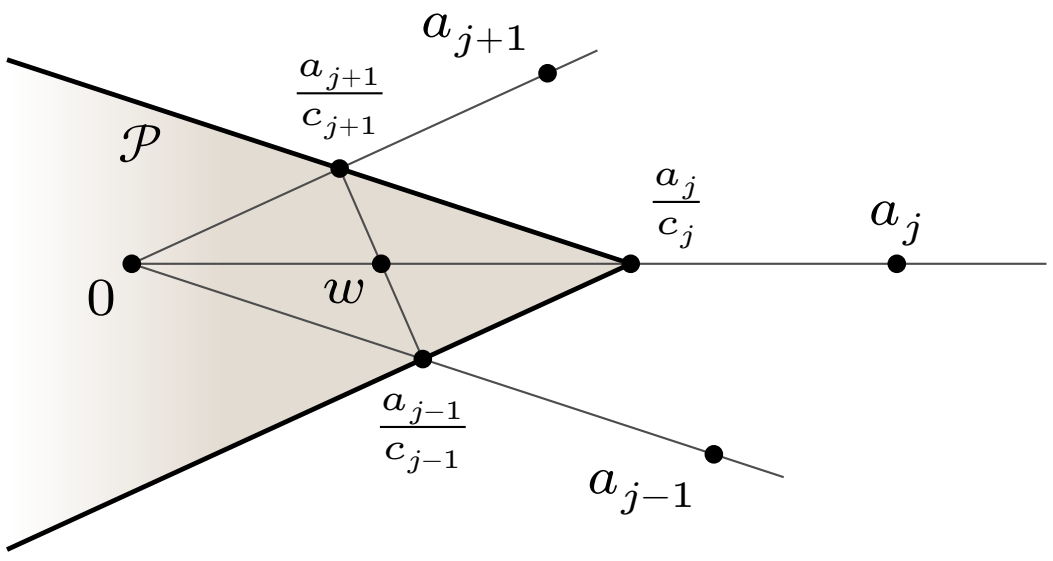
\begin{figure}[H]
    \centering
    \begin{tikzpicture}[fig, x=0.55cm, y=0.42cm]
        \shade[shading=figfadeleft] (-1.5,3.214) -- (6,0) -- (-1.5,-4.5) -- cycle;
        \draw[outline] (-1.5,3.214) -- (6,0) -- (-1.5,-4.5);

        \draw[thin line] (0,0) -- (5.6,3.36);
        \draw[thin line] (0,0) -- (11,0);
        \draw[thin line] (0,0) -- (7.84,-3.36);
        \draw[thin line] (2.5,1.5) -- (3.5,-1.5);

        \node[pt, label={[lab]below left:$0$}] at (0,0) {};
        \node[pt, label={[lab]below left:$w$}] at (3,0) {};
        \node[pt, label={[lab, label distance=2pt]above:$\frac{a_{j+1}}{c_{j+1}}$}] at (2.5,1.5) {};
        \node[pt, label={[lab]above right:$\frac{a_j}{c_j}$}] at (6,0) {};
        \node[pt, label={[lab, label distance=3pt]below:$\frac{a_{j-1}}{c_{j-1}}$}] at (3.5,-1.5) {};
        \node[pt, label={[lab]above left:$a_{j+1}$}] at (5,3) {};
        \node[pt, label={[lab]above:$a_j$}] at (9.2,0) {};
        \node[pt, label={[lab]below left:$a_{j-1}$}] at (7,-3) {};

        \node[lab] at (0.1,1.9) {$\calP$};
    \end{tikzpicture}
    \caption{The point $w$ inside the polygon $\calP$.}
    \label{fig:w}
\end{figure}

The bound of Theorem~\ref{t410} is most likely not sharp.
In several special cases the stronger inequality $b(\calP) \le 9$ is known: for lattice polygons it follows from Scott's theorem \cite{Sco76}, for polygons of denominator at most $17$ from \cite[Classification~5.7]{Boh24}, and for triangles it was proved in \cite[Theorem~1.1]{MW25}.
Whether it holds for every PIP with $i=1$ is an open question, see \cite[Remark~5.9]{Boh24} and \cite[Section~1]{MW25}. We strongly believe that it does.


\begin{thebibliography}{PRV00}
\bibitem[Boh24]{Boh24} M. Bohnert, \emph{Quasi-period collapse in half-integral polygons}, preprint, arXiv:2405.13404, 2024.

\bibitem[BS24]{BS24} M. Bohnert and J. Springer, \emph{Generalizations of Scott's inequality and Pick's formula to rational polygons}, preprint, arXiv:2411.11187, 2024.

\bibitem[Ehr62]{Ehr62} E. Ehrhart, \emph{Sur les polyèdres rationnels homothétiques à $n$ dimensions}, C. R. Acad. Sci. Paris \textbf{254} (1962), 616--618.

\bibitem[Ful93]{Ful93} W. Fulton, \emph{Introduction to toric varieties}, Ann. of Math. Stud., vol.~131, Princeton Univ. Press, Princeton, NJ, 1993.

\bibitem[HM08]{HM08} C. Haase and T. B. McAllister, \emph{Quasi-period collapse and $\mathrm{GL}_n(\mathbb{Z})$-scissors congruence in rational polytopes}, Integer points in polyhedra, Contemp. Math., vol.~452, Amer. Math. Soc., Providence, RI, 2008, pp.~115--122.

\bibitem[MM17]{MM17} T. B. McAllister and M. Moriarity, \emph{Ehrhart quasi-period collapse in rational polygons}, J. Combin. Theory Ser. A \textbf{150} (2017), 377--385.

\bibitem[MW05]{MW05} T. B. McAllister and K. M. Woods, \emph{The minimum period of the Ehrhart quasi-polynomial of a rational polytope}, J. Combin. Theory Ser. A \textbf{109} (2005), no.~2, 345--352.

\bibitem[MW25]{MW25} T. B. McAllister and J. S. Williford, \emph{Boundaries of pseudointegral polygons}, preprint, arXiv:2501.00667, 2025.

\bibitem[Pic99]{Pic99} G. Pick, \emph{Geometrisches zur Zahlenlehre}, Sitzungsber. Lotos (Prag) (N.F.) \textbf{19} (1899), 311--319.

\bibitem[PRV00]{PRV00} B. Poonen and F. Rodriguez-Villegas, \emph{Lattice polygons and the number 12}, Amer. Math. Monthly \textbf{107} (2000), no.~3, 238--250.

\bibitem[Sco76]{Sco76} P. R. Scott, \emph{On convex lattice polygons}, Bull. Austral. Math. Soc. \textbf{15} (1976), no.~3, 395--399.

\end{thebibliography}
\end{document}